\documentclass[a4paper,11pt]{article}
\usepackage{amsmath,amsfonts,mathrsfs,amssymb,amsthm,color}
\usepackage{indentfirst,microtype,needspace}
\usepackage[hidelinks]{hyperref}
\numberwithin{equation}{section}

\newtheorem{theorem}{Theorem}[section]
\newtheorem{lemma}[theorem]{Lemma}
\newtheorem{corollary}[theorem]{Corollary}
\theoremstyle{definition}
\newtheorem{remark}[theorem]{Remark}
\newtheorem{question}[theorem]{Question}

\newcommand{\R}{\mathbb R}
\newcommand{\C}{\mathbb C}
\newcommand{\D}{\mathbb D}
\newcommand{\dd}{\,\mathrm{d}}
\newcommand{\db}{\bar\partial}
\newcommand{\A}{\mathcal A}
\newcommand{\T}{\mathcal T}
\newcommand{\eps}{\varepsilon}
\DeclareMathOperator{\osc}{osc}
\DeclareMathOperator{\dist}{dist}
\DeclareMathOperator{\supp}{supp}

\hypersetup{
  pdfauthor={Ao Xiao},
  pdftitle={A Four-Point Characterization of Holomorphic Functions},
  pdfsubject={Complex analysis in one variable},
  pdfkeywords={Holomorphic functions, difference quotients, orthocenter, harmonic functions}
}
\begin{document}

\title{A Four-Point Characterization of Holomorphic Functions}
\author{Ao Xiao\\
{\small College of Mathematics and Statistics, Northwest Normal University,}\\
{\small Lanzhou 730070, Gansu, P.~R.~China}}
\date{}
\maketitle
\footnotetext[0]{\hspace*{-1.8em}E-mail address:
\href{mailto:xiaoao2math@163.com}{xiaoao2math@163.com} (A.~Xiao).\\
ORCID: \href{https://orcid.org/0009-0009-8987-1104}{0009-0009-8987-1104}.\\
Corresponding author: Ao Xiao.}

\begin{abstract}
Let $f$ be a continuous function on a plane domain. We prove that $f$ is
holomorphic if and only if at each point $a$ there is an acute triangle
with orthocenter $a$ such that the three complex difference quotients
from $a$ to the vertices agree asymptotically as the triangle contracts
about $a$. This criterion uses only four function values at each scale.
No individual quotient is assumed to have a finite limit. The triangle
may vary with the center, and no uniformity in the center is required.
More generally, we characterize holomorphy by the conditions
$L_t f(a)=O_a(t)$ and $B_t f(a)=o_a(t)$ as the contraction factor
$t$ tends to zero through positive values. The operators are weighted sums of increments determined
by the barycentric coordinates of the orthocenter. Geometric cancellation
identities, a local oscillation estimate and a blow-up argument yield
an error bound for approximation by holomorphic affine functions.
We use this bound to prove that the distributional $\db$-derivative
vanishes. We also obtain a criterion involving only vertex values at
two successive scales.
\end{abstract}

{\small\noindent\textbf{Keywords:} Holomorphic functions, difference quotients, orthocenter, harmonic functions.\par}
{\small\noindent\textbf{2020 Mathematics Subject Classification:}
Primary 30A05. Secondary 31A05, 46F10.\par}

\baselineskip 20pt

\section{Introduction}\label{sec:intro}

Let $D$ be a plane domain. We denote by $C(D)$ the space of continuous
complex-valued functions on $D$ and write
\[
 \partial=\frac12(\partial_x-i\partial_y),\qquad
 \db=\frac12(\partial_x+i\partial_y).
\]
For $f\in C^1(D)$, holomorphy is equivalent to the Cauchy--Riemann
equation $\db f=0$. By Morera's theorem, $f\in C(D)$ is holomorphic if
the integral of $f(z)\dd z$ around the boundary of every closed
triangle contained in $D$ vanishes \cite{Ahlfors}.

The Looman--Men'shov theorem relaxes the regularity required in the
differential criterion. A continuous $f$ is holomorphic if its two
partial derivatives exist and are finite outside an at most countable
set and the Cauchy--Riemann equations hold almost everywhere.
See \cite[p.~77]{Dolzhenko} and \cite{GrayMorris} for the stated
formulation, and \cite{Looman} for the original work.

Another approach is to restrict the directions of approach to each point.
For orientation-preserving homeomorphisms, Men'shov
\cite[pp.~142--143]{Menchoff} gave a criterion requiring the
\emph{modulus} of the difference quotient to have the same finite
limit along three pairwise noncollinear rays at each point.
The two-ray case of the Men'shov--Trokhimchuk theorem asserts that a
continuous function is holomorphic if, at each point, its complex
difference quotient has a common finite limit along two noncollinear
rays issuing from that point. The rays may depend on the point. See Trokhimchuk \cite{Trokhimchuk} and the account of condition
$K'''$ in Dolzhenko \cite[pp.~73--74]{Dolzhenko}.

Xiao and Guo \cite[Theorem~1.1]{XiaoGuo} proved an infinitesimal form of
Morera's theorem. For $f\in C(D)$, the condition
\[
 \int_{|\zeta-a|=r} f(\zeta)\dd\zeta=o_a(r^2)
 \qquad (r\to0^+)
\]
at every $a\in D$ implies holomorphy. Their argument passes from a circular
integral to an asymptotic mean-value identity for a primitive.

We ask whether holomorphy can be detected from finitely many values at
each scale without assuming the existence of any finite directional
derivative. We compare complex difference quotients at a common scale
using an acute triangle. Fix $a\in D$ and let the triangle have
orthocenter $a$ and vertices $a+v_1,a+v_2,a+v_3$. Its contraction about
$a$ by a factor $t>0$ gives
\begin{equation}\label{eq:quotient}
 Q_j(a,t)=\frac{f(a+tv_j)-f(a)}{tv_j},\qquad 1\le j\le3 .
\end{equation}
We take $t>0$ sufficiently small that the contracted triangle lies in
$D$. The three vertices may be at different distances from $a$.

If $f\in C^1(D)$, Taylor's formula gives
\begin{equation}\label{eq:firstorder}
 Q_j(a,t)=\partial f(a)+\frac{\overline{v_j}}{v_j}\,\db f(a)+o(1)
 \qquad (t\to0^+).
\end{equation}
The three lines through $a$ and the vertices are distinct, so the
coefficients of $\db f(a)$ in \eqref{eq:firstorder} are pairwise distinct.
Thus $Q_j(a,t)-Q_k(a,t)\to0$ for even one pair $j\ne k$ forces
$\db f(a)=0$ in the $C^1$ case. For a continuous function we use all
three directions.

To exploit these expansions, it is convenient to combine the increments
with the barycentric weights. The operator $L_t$ provides a positive
weighted mean of increments and will be used to control oscillation,
while $t^{-1}B_t$ detects the antiholomorphic derivative on smooth
functions.

Let $p_j$ be the barycentric coordinates of $a$ in the triangle, so
$\sum_jp_j=1$ and $\sum_jp_jv_j=0$. For each fixed choice of triangle
define
\begin{equation}\label{eq:operators}
 \begin{aligned}
 L_t f(a)&=\sum_jp_j\bigl(f(a+tv_j)-f(a)\bigr),\\
 B_t f(a)&=\sum_jp_jv_j\bigl(f(a+tv_j)-f(a)\bigr).
 \end{aligned}
\end{equation}

\Needspace{9\baselineskip}
\begin{theorem}\label{thm:main}
Let $D\subset\C$ be a domain and let $f\in C(D)$. Then $f$ is holomorphic
in $D$ if and only if for every $a\in D$ there is an acute triangle
with orthocenter $a$ and vertices $a+v_1,a+v_2,a+v_3$, with barycentric
coordinates $p_1,p_2,p_3$ of $a$, such that
\begin{equation}\label{eq:general}
 L_t f(a)=O_a(t),\qquad B_t f(a)=o_a(t)\qquad(t\to0^+),
\end{equation}
where $L_t,B_t$ are defined in \eqref{eq:operators}. The triangle is
fixed at each center as $t$ varies.
\end{theorem}

\begin{corollary}[Four-point characterization]\label{cor:fourpoint}
Let $D\subset\C$ be a domain and let $f\in C(D)$. Then $f$ is holomorphic
in $D$ if and only if for every $a\in D$ there is an acute triangle
with orthocenter $a$ and vertices $a+v_1,a+v_2,a+v_3$ such that
\begin{equation}\label{eq:main}
 \lim_{t\to0^+}\max_{1\le j,k\le3}
       |Q_j(a,t)-Q_k(a,t)|=0 .
\end{equation}
\end{corollary}

In both statements the triangle is fixed at each center as $t$ varies.
Its shape and orientation may depend on $a$, with no measurable choice
required. The limit in \eqref{eq:main} is taken through all sufficiently
small positive $t$. No uniformity in $a$ is required.

Both Theorem~\ref{thm:main} and Corollary~\ref{cor:fourpoint} involve
only four function values at each scale, one at $a$ and three at the
vertices. The condition of Xiao and Guo \cite{XiaoGuo} involves an
integral over the entire circle. In this sense $B_t$ is a discrete
three-vertex analogue of that integral, while the present proof also
uses the bound $L_t f(a)=O_a(t)$. Moreover, unlike the classical
directional differentiability criteria discussed above,
Corollary~\ref{cor:fourpoint} does not require any individual
difference quotient in \eqref{eq:quotient} to have a finite limit.

\subsection{Proof Strategy}

The two operators in \eqref{eq:operators} annihilate holomorphic affine
functions. The weights in $L_t$ are positive, and
$t^{-1}B_t\phi(a)\to 2c\,\db\phi(a)$ as $t\to0^+$ for smooth $\phi$,
where $c>0$ is given by Lemma~\ref{lem:geometry}.
To prove Theorem~\ref{thm:main},
we use Baire's theorem under \eqref{eq:general} to obtain uniform
geometric and discrete bounds on a relatively open part of the support
of $\db f$.

An intersection argument for short segments and harmonic comparison
yield a local oscillation estimate. If the best holomorphic affine
approximation error were too large, this estimate would give a nontrivial
blow-up limit. The first operator makes the limit harmonic, its growth
forces it to be real affine, and the second operator eliminates the
antiholomorphic term, contradicting the normalization. The resulting
approximation bound gives a local $L^\infty$ density for $\db f$.
A second rescaling at Lebesgue points shows that the density vanishes.
Corollary~\ref{cor:fourpoint} follows from the cancellation identities.

\subsection{Organization of the Paper}

Section~\ref{sec:prelim} establishes the geometric identities, a local
oscillation estimate and its compactness consequence.
Section~\ref{sec:proof} proves Theorem~\ref{thm:main} and
Corollary~\ref{cor:fourpoint}. Section~\ref{sec:remarks} discusses the
pointwise hypothesis, gives a two-scale vertex criterion and poses
the single-scale question.

\section{Preliminaries}\label{sec:prelim}

Write $\D(a,r)=\{z\in\C:|z-a|<r\}$ and $\D_r=\D(0,r)$.
We identify $v\in\C$ with a real column vector when taking inner
products $v\cdot w=\operatorname{Re}(v\overline w)$ or forming the
matrix $vv^{\mathsf T}$. We write $U\Subset\Omega$ if $\overline U$
is a compact subset of $\Omega$, and use $\dd A$ for plane area measure.
Sums over vertices run from $1$ to $3$.

\begin{lemma}\label{lem:geometry}
Let $a$ be the orthocenter of an acute triangle with vertices $a+v_j$,
and let $p_j$ be the barycentric coordinates of $a$. Then
\begin{equation}\label{eq:center}
 p_j>0,\qquad \sum_jp_j=1,\qquad \sum_jp_jv_j=0 .
\end{equation}
There is a constant $c>0$ such that $v_i\cdot v_j=-c$ for $i\ne j$ and
\begin{equation}\label{eq:moments}
 \sum_j p_jv_jv_j^{\mathsf T}=cI_2,\qquad
 \sum_j p_jv_j^2=0,\qquad
 \sum_j p_j|v_j|^2=2c .
\end{equation}
\end{lemma}

\begin{proof}
The orthocenter is interior, which gives \eqref{eq:center}.
For distinct $i,j,k$ the altitude through $a+v_i$ gives
$v_i\cdot(v_j-v_k)=0$. Thus the three off-diagonal inner products
have a common value $d$. Taking the inner product of the last identity
in \eqref{eq:center} with $v_i$ yields
$p_i|v_i|^2+(1-p_i)d=0$. Hence $d=-c<0$ and
$p_i(|v_i|^2+c)=c$.
For $G=\sum_jp_jv_jv_j^{\mathsf T}$ we now have
\[
 Gv_i=p_i|v_i|^2v_i-c\sum_{j\ne i}p_jv_j
      =p_i(|v_i|^2+c)v_i=cv_i.
\]
The vectors $v_i$ span $\R^2$, so $G=cI_2$. Its trace gives the last
identity in \eqref{eq:moments}. The difference of the diagonal entries
plus $2i$ times the off-diagonal entry is $\sum_jp_jv_j^2$.
\end{proof}

For the operators in \eqref{eq:operators}, we write
$L_t^\theta,B_t^\theta$ when specifying the data
$\theta=((v_j)_j,(p_j)_j,c)$.

\begin{lemma}\label{lem:operators}
Both operators in \eqref{eq:operators} annihilate every function
$P(z)=b+dz$, $b,d\in\C$. Condition \eqref{eq:main} at $a$ implies
\begin{equation}\label{eq:small}
 L_t f(a)=o_a(t),\qquad B_t f(a)=o_a(t).
\end{equation}
For $\phi$ of class $C^2$ near $a$,
\begin{equation}\label{eq:expansion}
 L_t\phi(a)=\frac c2t^2\Delta\phi(a)+o(t^2),\qquad
 B_t\phi(a)=2ct\,\db\phi(a)+o(t).
\end{equation}
The second expansion holds already for $\phi$ of class $C^1$.
\end{lemma}

\begin{proof}
By \eqref{eq:center} and \eqref{eq:moments},
\[
 \frac{L_t f(a)}t=\sum_jp_jv_j(Q_j-Q_1),\qquad
 \frac{B_t f(a)}t=\sum_jp_jv_j^2(Q_j-Q_1),
\]
where $Q_j=Q_j(a,t)$. These identities prove the first two assertions.
In the real Taylor expansion for $L_t\phi(a)$ the linear term vanishes
by \eqref{eq:center}. The quadratic term is
\[
 \frac{t^2}{2}\sum_jp_j v_j^{\mathsf T}D^2\phi(a)v_j
   =\frac{ct^2}{2}\operatorname{tr}D^2\phi(a).
\]
For $B_t\phi(a)$ the coefficient of $t$ is
$\partial\phi(a)\sum_jp_jv_j^2+\db\phi(a)\sum_jp_j|v_j|^2
 =2c\,\db\phi(a)$.
\end{proof}

We shall normalize the triangles by $\max_j|v_j|=1$. Dividing the
vectors by $b=\max_j|v_j|$ replaces $L_t$ by $L_{t/b}$ and $B_t$ by
$b^{-1}B_{t/b}$. Thus the estimates in \eqref{eq:small} are preserved,
as are their big-$O$ versions.

For $0<\lambda\le1/3$, let $\T_\lambda$ be the family of normalized
data from Lemma~\ref{lem:geometry} satisfying
\begin{equation}\label{eq:shape}
 p_j,\ |v_j|,\ c\ge\lambda,\qquad
 \min_j e\cdot\frac{v_j}{|v_j|}\le-\lambda
 \quad\text{for every unit vector } e .
\end{equation}
Each normalized triangle belongs to some $\T_\lambda$. If $e\cdot v_j\ge0$
for all $j$, then \eqref{eq:center} gives $e\cdot v_j=0$ for all $j$,
contrary to spanning. The minimum in \eqref{eq:shape} is thus negative
and continuous in $e$, so its maximum on the unit circle is negative.

Each $\T_\lambda$ is compact. Its parameters are bounded, and the
identities and inequalities pass to limits. Since $c\ge\lambda$, the
limiting matrix $cI_2$ has rank two, which, together with
\eqref{eq:center}, excludes collinearity of the vertices.
The altitude identities and the positivity of the barycentric
coordinates persist, so the limiting triangle is acute.

The bound $L_t f(a)=O_a(t)$ is weaker than the second-order
asymptotic mean-value condition suggested by \eqref{eq:expansion}.
We use the positive weights to control oscillation.
For real $u$ let $\osc_U u=\sup_Uu-\inf_Uu$.

\begin{lemma}\label{lem:osc}
Let $u$ be a bounded continuous real function on $\D_1$, harmonic
on $\D_1\setminus K$, where $K$ is relatively closed in $\D_1$.
Suppose that, for each $x\in K\cap\D_{1/2}$, there are data
$\theta_x\in\T_\lambda$ such that
\begin{equation}\label{eq:oschyp}
 |L_t^{\theta_x}u(x)|\le At\qquad (0<t<1/2)
\end{equation}
with $A\ge0$ independent of $x$. There are $\sigma,q\in(0,1)$
and $C_\lambda<\infty$, depending only on $\lambda$, such that
\begin{equation}\label{eq:osc}
 \osc_{\D_\sigma}u\le q\osc_{\D_1}u+C_\lambda A .
\end{equation}
\end{lemma}

\begin{proof}
Set $\tau=\lambda/8$, $\rho=\lambda^2/16$, and $\sigma=\rho/32$.
If $\omega=\osc_{\D_1}u=0$, then \eqref{eq:osc} holds.
If $A>\tau\omega$, the term $A/\tau$ bounds its left side.
Otherwise, replacing $u$ by $(u-\inf_{\D_1}u)/\omega$
and $A$ by $A/\omega$, we may assume $0\le u\le1$, $\omega=1$
and $A\le\tau$.

Suppose $x\in K\cap\D_\rho$ and $u(x)>1-\tau$.
For the triangle at $x$, \eqref{eq:oschyp} gives
\[
 \sum_jp_j\bigl(1-u(x+tv_j)\bigr)<\tau+A/2\le3\tau/2
 \qquad (0<t<1/2).
\]
Since $p_j\ge\lambda$, we have $1-u(x+tv_j)<3/16$ for each $j$.
Thus $u>3/4$ on each segment
$x+s v_j/|v_j|$, $0\le s<\lambda/2$, since $s/|v_j|<1/2$
and the directions are fixed at $x$. Applying the argument to $1-u$,
we obtain $u<1/4$ on the three corresponding segments from any
$y\in K\cap\D_\rho$ with $u(y)<\tau$.

Such $x$ and $y$ cannot both occur. By \eqref{eq:shape}, the three rays
at $x$ cannot lie in a closed half-plane through $x$ and thus bound
three sectors of angle less than $\pi$. If $y$ lies on a ray, then
$|y-x|<2\rho<\lambda/2$ gives a contradiction. Otherwise let $e$ be
the unit vector along the internal bisector of the sector containing
$y$. Every point $z$ in the sector satisfies $e\cdot(z-x)>0$.
Choose one of the three unit directions $\xi$ at $y$ with
$e\cdot\xi\le-\lambda$. Then
$e\cdot(y+(3\rho/\lambda)\xi-x)<2\rho-3\rho<0$.
The segment from $y$ to $y+(3\rho/\lambda)\xi$ meets a boundary
ray of the sector, possibly at $x$. Since $2\rho+3\rho/\lambda<\lambda/2$,
the meeting point lies on both prescribed segments, contradicting the
two bounds for $u$.

Replacing $u$ by $1-u$ if necessary, assume $u\le1-\tau$ on
$K\cap\D_\rho$. Then $v=\min\{(1-u)/\tau,1\}$ is superharmonic
on $\D_\rho$. Off $K$ it is locally the minimum of two harmonic
functions, and on $K$ it takes its maximum value $1$, so the local
super-mean inequality holds there as well (see
\cite[Ch.~2]{Ransford}).

Suppose first that $u(y)<\tau$ for some $y\in K\cap\D_{\rho/8}$.
Take a closed segment $I$ of length $\ell=\rho/8$ from $y$ along
one of its three directions. We have $I\subset\D_{\rho/4}$ and $v=1$
on $I$. With $\dd s$ denoting arclength, put
\[
 W(z)=\frac1\ell\int_I \log\frac{\rho/2}{|z-w|}\dd s(w).
\]
The potential is harmonic off $I$ and continuous everywhere.
Indeed, projection onto the line of $I$ bounds the integral of
$-\log|z-w|$ over $w\in I$ with $|z-w|<\delta<1$ by
$2\int_0^\delta|\log s|\dd s$, uniformly in $z$, so truncation at the
singularity gives a uniform approximation by continuous functions.
We have $W\le0$ on $\partial\D_\rho$.
At a point of $I$ at distance $b$ from one endpoint,
\[
 \ell W(z)=\int_0^b\log\frac{\rho}{2s}\dd s+
            \int_0^{\ell-b}\log\frac{\rho}{2s}\dd s .
\]
The maximum occurs at $b=\ell/2$, giving $W\le1+\log8<4$ on $I$.
For $z\in\D_{\rho/8}$ and $w\in I$, we have $|z-w|\le3\rho/8$,
so $W(z)\ge\log(4/3)$. By comparison on $\D_\rho\setminus I$,
$v\ge W/4$, hence $u\le1-\tfrac{\tau}{4}\log(4/3)$ on
$\D_{\rho/8}$.

In the remaining case $u\ge\tau$ on $K\cap\D_{\rho/8}$. Now
$w=\min\{u/\tau,1\}$ is also superharmonic on $\D_{\rho/8}$, and
$v+w\ge1$. For $x,y\in\D_\sigma$ the disks of radius $\rho/12$
centered at $x$ and $y$ both contain $\D_\sigma$ and have closures
in $\D_{\rho/8}$. By the area mean inequality and nonnegativity,
\[
 v(x)+w(y)\ge
 \frac{1}{\pi(\rho/12)^2}\int_{\D_\sigma}(v+w)\dd A
 \ge\left(\frac{\rho/32}{\rho/12}\right)^2=\frac9{64}.
\]
Since $1-u(x)+u(y)\ge\tau(v(x)+w(y))$, the oscillation on
$\D_\sigma$ is at most $1-9\tau/64$. Thus \eqref{eq:osc} holds with
$q=1-\tau\min\{\tfrac14\log(4/3),9/64\}$ and $C_\lambda=1/\tau$.
\end{proof}

\Needspace{10\baselineskip}
\begin{corollary}\label{cor:compact}
Let $\Omega$ and $\Omega_n$ be open, with each compact subset of
$\Omega$ contained in $\Omega_n$ for all large $n$. Let
$u_n\in C(\Omega_n)$ be harmonic componentwise off a relatively
closed set $K_n\subset\Omega_n$ and locally uniformly bounded in
$\Omega$.
Fix $\lambda>0$ as in \eqref{eq:shape}. Suppose that for each
$U\Subset\Omega$ there are $A<\infty$ and $t_0>0$ such that, for all
large $n$ and all $x\in K_n\cap U$, one can choose
$\theta_{n,x}\in\T_\lambda$ with
$|L_t^{\theta_{n,x}}u_n(x)|\le At$ for $0<t<t_0$.
Here $t_0$ is chosen so that the indicated values are defined.
On each compact subset of $\Omega$ the tail of the sequence is
equicontinuous. In particular, a subsequence converges locally
uniformly in $\Omega$. Both the sets and the triangles may vary with $n$.
\end{corollary}

\begin{proof}
Let $u$ be a real component of $u_n$. For a compact set
$K\subset\Omega$, choose an open $U$ with $K\subset U\Subset\Omega$
and take $0<R<2t_0$ so that $\overline{\D(x,R)}\subset U$ for every
$x\in K$. Applying Lemma~\ref{lem:osc} to $u(x+Rz)$ gives the error
coefficient $AR$. Iteration yields
\[
 \osc_{\D(x,\sigma^kR)}u
 \le q^k\osc_{\D(x,R)}u+
 C_\lambda AR\sum_{j=0}^{k-1}q^{k-1-j}\sigma^j .
\]
The sum is at most $k\max\{q,\sigma\}^{k-1}$. Both terms tend to
zero uniformly for $x\in K$ and all large $n$. Arzel\`a--Ascoli
on a compact exhaustion gives the subsequence.
\end{proof}

\section{Proof of the Main Theorem}\label{sec:proof}

\begin{proof}[Proof of Theorem~\ref{thm:main}]
If $f$ is holomorphic, then $Q_j(a,t)\to f'(a)$ for each $j$, so
\eqref{eq:main} holds. By Lemma~\ref{lem:operators}, \eqref{eq:small}
follows, and hence \eqref{eq:general}.
For sufficiency, normalize the triangles by $\max_j|v_j|=1$ as in
Section~\ref{sec:prelim}.
\par\nobreak\smallskip
\noindent\textit{Step 1. Localization by Baire's theorem.}
Let $T=\db f$ in $\mathcal D'(D)$ and $E=\supp T$, with support
taken relative to $D$. By Weyl's lemma for $\db$, $f$ is holomorphic
on $D\setminus E$ \cite[Appendix~A]{AIM}.

Suppose $E\ne\varnothing$. For each integer $m\ge3$ let $E_m$ consist
of those $a\in E$ with $\dist(a,\C\setminus D)\ge2/m$ for which
some $\theta\in\T_{1/m}$ satisfies
\begin{equation}\label{eq:baire}
 |L_t^\theta f(a)|+|B_t^\theta f(a)|\le mt
 \qquad(0<t<1/m).
\end{equation}
We take the distance to the empty set to be infinite.
If $a_n\in E_m$ tends to $a\in E$, then
$\dist(a,\C\setminus D)\ge2/m$. By compactness of $\T_{1/m}$,
a subsequence of the corresponding data converges in $\T_{1/m}$.
Continuity of $f$ passes \eqref{eq:baire} to the limit for each fixed
$t$ in the indicated interval, with the same subsequence independent
of $t$. Thus $E_m$ is relatively closed in $E$.

By \eqref{eq:general}, $E=\bigcup_{m\ge3}E_m$. Since $E$ is locally
compact and Hausdorff, Baire's theorem \cite{Folland} gives a disk
$V\Subset D$ and an $m$ with $\varnothing\ne V\cap E\subset E_m$.
Fix $\lambda=1/m$. The bound for $B_t f$ in \eqref{eq:baire} is
$O(t)$, and we return to the pointwise choice in \eqref{eq:general}
in Step~5.

\medskip
\Needspace{6\baselineskip}
\noindent\textit{Step 2. Holomorphic affine approximation.}
Choose a disk $V_1\Subset V$ meeting $E$ and put
$K_1=E\cap\overline V_1$. Take $r_0>0$ so that $2r_0<1/m$
and the closed $2r_0$-neighborhood of $K_1$ lies in $V$.
For $\A=\{z\mapsto b+dz:b,d\in\C\}$ set
\[
 e(x,r)=\min_{P\in\A}\max_{|z-x|\le r}|f(z)-P(z)|
 \qquad (x\in K_1,\ 0<r\le r_0).
\]
After rescaling, $e(x,r)$ is the distance of $f(x+r\,\cdot)$ from
$\A$ in $C(\overline{\D_1})$. A bounded minimizing sequence in the
finite-dimensional space $\A$ has a convergent subsequence.
The distance to $\A$ is $1$-Lipschitz, so $e$ is continuous by uniform
continuity of $f$ on the closed $2r_0$-neighborhood of $K_1$.

We claim that for some $C<\infty$,
\begin{equation}\label{eq:affine}
 e(x,r)\le Cr\qquad (x\in K_1,\ 0<r\le r_0).
\end{equation}
If this fails, choose $s_n\to0^+$ so that
\[
 M_n=\max_{\substack{x\in K_1\\ s_n\le r\le r_0}}
            \frac{e(x,r)}{r}\longrightarrow\infty .
\]
After discarding finitely many terms, let $(x_n,r_n)$ attain the
maximum $M_n>0$. Since $e\le\sup_{\overline V}|f|$, we have $r_n\to0^+$.
Choose a minimizer $P_n$ for $e(x_n,r_n)$.

\medskip
\noindent\textit{Step 3. Blow-up and compactness.}
On $(D-x_n)/r_n$ define
\[
 F_n(z)=\frac{f(x_n+r_nz)-P_n(x_n+r_nz)}{r_nM_n},
 \qquad E_n=\frac{E-x_n}{r_n}.
\]
Write
$\|u\|_R=\sup_{\overline{\D_R}}|u|$ and
$d_R(u)=\inf_{P\in\A}\|u-P\|_R$.
Affine changes of variable preserve $\A$, and $Rr_n\ge r_n\ge s_n$
for $R\ge1$, so the maximum defining $M_n$ gives
\begin{equation}\label{eq:norm}
 \|F_n\|_1=d_1(F_n)=1,\qquad
 d_R(F_n)=\frac{e(x_n,Rr_n)}{r_nM_n}\le R
 \quad (1\le R\le r_0/r_n).
\end{equation}

For integers $j\ge0$ with $2^j\le r_0/r_n$, let $P_{n,j}$ be a best
approximation to $F_n$ in $\|\cdot\|_{2^j}$, with $P_{n,0}=0$.
For successive indices, $\|P_{n,j+1}-P_{n,j}\|_{2^j}\le
2^{j+1}+2^j=3\cdot2^j$.
Since $\|b+dz\|_R=|b|+R|d|$, the constant terms differ by at most
$3\cdot2^j$ and the slopes by at most $3$. Thus the constant term and
slope of $P_{n,j}$ are bounded in modulus by $3(2^j-1)$ and $3j$,
respectively. Adding the approximation error yields
\begin{equation}\label{eq:growth}
 \|F_n\|_{2^j}\le C_0(1+j)2^j\qquad (1\le 2^j\le r_0/r_n),
\end{equation}
with $C_0=4$.

The functions $F_n$ are holomorphic off $E_n$ in their domains.
For fixed $R,S>0$, if $n$ is large enough, then
$x_n+r_n\D_R\subset V$ and $r_n S<1/m$.
For each $y\in E_n\cap\D_R$ use the data $\theta\in\T_\lambda$
from \eqref{eq:baire} at $x_n+r_ny$. Since the two operators
annihilate $P_n$,
\begin{equation}\label{eq:scaled}
 |L_t^\theta F_n(y)|+|B_t^\theta F_n(y)|
 \le \frac{mt}{M_n}\qquad (0<t<S).
\end{equation}
By \eqref{eq:growth}, \eqref{eq:scaled} and Corollary~\ref{cor:compact},
a subsequence converges locally uniformly on $\C$ to a continuous $F$.
Since $|d_1(F_n)-d_1(F)|\le\|F_n-F\|_1$,
\eqref{eq:norm} gives $d_1(F)=1$.

The functions $\dist(\cdot,E_n)$ are $1$-Lipschitz and vanish at
$0$. By Arzel\`a--Ascoli, a further subsequence converges locally
uniformly to $d$. Put $E_*=\{d=0\}$, so $0\in E_*$. On each compact
subset of $\C\setminus E_*$, $d$ has a positive minimum, and the
subset eventually misses $E_n$. Hence $F$ is holomorphic on
$\C\setminus E_*$.

For $y\in E_*$ choose $y_n\in E_n$ with
$|y_n-y|\le\dist(y,E_n)+1/n$. Then $y_n\to y$.
By compactness, the data in \eqref{eq:scaled} at $y_n$ have a
subsequence converging to $\theta_y\in\T_\lambda$. This subsequence
may depend on $y$. For each fixed $t>0$, the moving vertices converge
and lie in a fixed compact disk, so local uniform convergence gives
\begin{equation}\label{eq:exact}
 L_t^{\theta_y}F(y)=B_t^{\theta_y}F(y)=0\qquad(t>0).
\end{equation}
The same limiting data work for all $t$, since the choices at $y_n$
are independent of the scale.

To prove componentwise harmonicity, we use comparison for the
discrete mean in \eqref{eq:exact} (cf. \cite{Kuznetsov} for the circular
mean criterion). Let $u$ be either real component of $F$, and let $H$
be its harmonic extension from $\partial\D(b,R)$ to the disk
$\D(b,R)$, continuous up to the boundary \cite[Theorem~1.17]{ABR}.
If $u-H$ is positive somewhere, then for sufficiently small $\eps>0$,
$U(z)=u(z)-H(z)+\eps(|z-b|^2-R^2)$ has a positive maximum at an
interior point $y$. If $y\notin E_*$, this contradicts
$\Delta U(y)=4\eps>0$. If $y\in E_*$, then $L_t^{\theta_y}u(y)=0$
by \eqref{eq:exact}. Applying \eqref{eq:expansion} to the smooth
function $U-u$ gives
\[
 L_t^{\theta_y}U(y)=2c\eps t^2+o(t^2)>0
\]
for small $t$, with $c>0$ from $\theta_y$. This contradicts the
maximum at $y$, since the weights are positive and sum to one.
Applying the argument to $-u$ gives $u=H$.

Passing to the limit in \eqref{eq:growth} on dyadic disks gives
$\|F\|_R=O(R\log(2+R))$ as $R\to\infty$. At each fixed $z$,
the interior estimates for harmonic functions \cite[Theorem~2.4]{ABR}
bound each second derivative by $C'R^{-2}\|F\|_{R+|z|}$ with $C'$
independent of $R$. Letting $R\to\infty$ gives
$F(z)=b_0+b_1z+b_2\bar z$. At $0\in E_*$, the second identity
in \eqref{eq:exact} reads $2ctb_2=0$. Hence $F\in\A$,
contrary to $d_1(F)=1$. This proves \eqref{eq:affine}.

\medskip
\noindent\textit{Step 4. Elimination of the singular part.}
Choose a disk $V_2\Subset V_1$ meeting $E$.
Let $\eta\in C_c^\infty(\D_1)$ be nonnegative with integral one and
set $\eta_r(z)=r^{-2}\eta(z/r)$. For $2r<r_0$ and
$r<\dist(\overline V_2,\C\setminus V_1)$, the local convolution
$T*\eta_r$ is defined on $V_2$ \cite{Hormander}.
It vanishes at $y\in V_2$ if $\D(y,r)$ misses $E$. Otherwise choose
$x\in E\cap\D(y,r)\subset K_1$. Since $\D(y,r)\subset\D(x,2r)$,
\eqref{eq:affine} gives $P\in\A$ with $|f-P|\le2Cr$ on
$\D(x,2r)$. As $\db P=0$,
\[
 |(T*\eta_r)(y)|
 =\left|\int_{\D(y,r)}(f(w)-P(w))\,(\db\eta_r)(y-w)\dd A(w)\right|
 \le 2Cr\|\db\eta_r\|_{L^1(\C)}
 =2C\|\db\eta\|_{L^1(\C)} .
\]
Since $T*\eta_r\to T$ in $\mathcal D'(V_2)$ as $r\to0^+$,
we have $|\langle T,\phi\rangle|\le
2C\|\db\eta\|_{L^1(\C)}\|\phi\|_{L^1(V_2)}$ for every
$\phi\in C_c^\infty(V_2)$. By density and $L^1$ duality
\cite{Folland},
\begin{equation}\label{eq:density}
 \db f=g\quad\text{in }\mathcal D'(V_2),\qquad g\in L^\infty(V_2).
\end{equation}

\medskip
\noindent\textit{Step 5. Vanishing of the density.}
If $E\cap V_2$ has measure zero, then $g=0$ almost everywhere on $V_2$
by the definition of support, contradicting $V_2\cap E\ne\varnothing$.
Thus assume that $E\cap V_2$ has positive measure and fix a Lebesgue
point $x$ of $g$ in $E\cap V_2$.
For $0<r<r_0$ with $\overline{\D(x,r)}\subset V_2$, let $P_{x,r}$
attain $e(x,r)$ and put
\[
 G_r(z)=\frac{f(x+rz)-P_{x,r}(x+rz)}r,\qquad z\in\D_1 .
\]
By \eqref{eq:affine}, $|G_r|\le C$, and $G_r$ is holomorphic in
$\D_1\setminus E_r$, where $E_r=(E-x)/r$. At each
$y\in E_r\cap\D_{1/2}$, the choice from \eqref{eq:baire} at $x+ry$
gives $|L_t^\theta G_r(y)|\le mt$ for $0<t<1/2$, since
$rt<1/m$ and $y+tv_j\in\D_1$. Starting with any sequence $r_n\to0^+$
and applying Corollary~\ref{cor:compact} on $\D_{1/2}$, we obtain
a subsequence $r_k\to0^+$ along which $G_{r_k}\to G$ locally uniformly
on $\D_{1/2}$.

Rescaling \eqref{eq:density} gives $\db G_r=g(x+r\,\cdot)$ in
$\mathcal D'(\D_1)$. Since $x$ is a Lebesgue point of $g$,
$g(x+r\,\cdot)\to g(x)$ in $L^1(\D_{1/2})$ as $r\to0^+$
\cite{Folland}. Passing to the distributional limit along $r_k$
gives $\db G=g(x)$ in $\mathcal D'(\D_{1/2})$.
By Weyl's lemma, $G(z)=g(x)\bar z+h(z)$ with $h$ holomorphic in
$\D_{1/2}$.

Now fix the normalized data $\theta_x$ from \eqref{eq:general} at $x$.
For $0<s<1/4$ all the points $sv_j$ are in $\overline{\D_{1/4}}$,
where the convergence is uniform. Hence
\[
 B_s^{\theta_x}G(0)
 =\lim_{k\to\infty}B_s^{\theta_x}G_{r_k}(0)
 =\lim_{k\to\infty}\frac{B_{r_ks}^{\theta_x} f(x)}{r_k}=0 .
\]
Divide by $s$ and let $s\to0^+$. By \eqref{eq:expansion},
$2c\,g(x)=0$ with $c>0$ from $\theta_x$, so $g(x)=0$.

Since the argument applies to every Lebesgue point of $g$ in
$E\cap V_2$, and almost every point of $V_2$ is a Lebesgue point of $g$
\cite{Folland}, while $g=0$ almost everywhere on $V_2\setminus E$
by the definition of support, we get $T=0$ on $V_2$, contradicting
$V_2\cap E\ne\varnothing$. This proves $E=\varnothing$, and Weyl's
lemma gives holomorphy on $D$.
\end{proof}

\begin{proof}[Proof of Corollary~\ref{cor:fourpoint}]
If $f$ is holomorphic, each $Q_j(a,t)$ tends to $f'(a)$, so
\eqref{eq:main} holds. Conversely, by Lemma~\ref{lem:operators},
\eqref{eq:main} implies $L_t f(a)=o_a(t)$ and $B_t f(a)=o_a(t)$.
These estimates are preserved when the triangles are normalized by
$\max_j|v_j|=1$ as in Section~\ref{sec:prelim}.
Theorem~\ref{thm:main} now applies.
\end{proof}

\section{Final Remarks}\label{sec:remarks}

\begin{remark}\label{rem:point}
At a single point, \eqref{eq:main} need not give a finite limit for
any of the quotients. The function $f(z)=z\log|z|$ for $z\ne0$,
extended by $f(0)=0$, is continuous. For an equilateral triangle
centered at $0$ with $|v_j|=1$, we have $Q_j(0,t)=\log t$ for all
three vertices. At $z\ne0$, however, $\db f(z)=z/(2\bar z)\ne0$.
By \eqref{eq:firstorder}, the hypothesis of Corollary~\ref{cor:fourpoint}
fails at every such point.
\end{remark}

\begin{remark}\label{rem:sharp}
The assumption $B_tf(a)=o_a(t)$ cannot be relaxed to $O_a(t)$.
For $f(z)=\bar z$ and any acute triangle with orthocenter $a$,
\[
 L_tf(a)=t\sum_jp_j\bar v_j=0,\qquad
 B_tf(a)=t\sum_jp_j|v_j|^2=2ct,
\]
by \eqref{eq:center} and \eqref{eq:moments}, although $f$ is not
holomorphic. Continuity alone gives only $L_t f(a)=o(1)$.
After localization in Step~1, the bound $L_t f(a)=O_a(t)$ supplies
the uniform constant $A$ in Lemma~\ref{lem:osc}, where positivity of
the weights yields bounds on segments of fixed length.
Our argument does not determine
whether the hypothesis $L_t f(a)=O_a(t)$ can be weakened or omitted
in the sufficiency direction. Acuteness gives $p_j>0$ and $c>0$, the basis for the
positive averaging in Lemma~\ref{lem:osc} and for the uniform family
$\T_\lambda$ in \eqref{eq:shape}; for right or obtuse triangles these
properties fail or degenerate.
\end{remark}

\Needspace{6\baselineskip}
\begin{remark}\label{rem:vertices}
One can dispense with the value at the orthocenter by comparing two
scales. For an acute triangle as in Lemma~\ref{lem:geometry}, put
$M_a(t)=\sum_jp_j f(a+tv_j)$ and
$N_a(t)=\sum_jp_jv_j f(a+tv_j)$.
A continuous function on $D$ is holomorphic if and only if at every
$a\in D$ one can choose such a triangle, fixed as $t$ varies, with
\begin{equation}\label{eq:twoscale}
 M_a(t)-M_a(t/2)=O_a(t),\qquad N_a(t)=o_a(t)\qquad(t\to0^+).
\end{equation}
Indeed, $L_t f(a)=M_a(t)-f(a)$ and $B_t f(a)=N_a(t)$ by
\eqref{eq:center}. Necessity follows from \eqref{eq:small} for
holomorphic functions. Conversely, fix $a$ and bound the first
difference in \eqref{eq:twoscale} by $C_a t$ for all sufficiently
small $t>0$. Since $M_a(2^{-k}t)\to f(a)$ by continuity,
\[
 |M_a(t)-f(a)|
 \le\sum_{k=0}^\infty
       |M_a(2^{-k}t)-M_a(2^{-k-1}t)|
 \le 2C_a t .
\]
Theorem~\ref{thm:main} now applies.
\end{remark}

\begin{question}\label{quest:three}
Fix
\[
 (v_1,v_2,v_3)=(1,-1+i,-1-2i),\qquad
 (p_1,p_2,p_3)=\tfrac16(3,2,1).
\]
These vectors have pairwise inner product $-1$, and $\sum_jp_jv_j=0$,
so they give an acute triangle with orthocenter at the origin.
If $f\in C(D)$ satisfies $N_a(t)=o_a(t)$ at every $a\in D$ for
these fixed data, must $f$ be holomorphic? This single-scale
question remains unresolved by the argument above.
\end{question}

\Needspace{5\baselineskip}
\section*{Declarations}
\pdfbookmark[1]{Declarations}{decl}
{\small\noindent\textbf{Funding.}\quad The author received no funding for this work.\par
\smallskip
\noindent\textbf{Competing interests.}\quad The author declares no competing interests.\par}

{\normalsize
\renewcommand{\refname}{\normalsize\centering References}
\pdfbookmark[1]{References}{refs}

}

\begin{thebibliography}{99}
\setlength{\itemsep}{5pt}
\setlength{\parskip}{0pt}
\interlinepenalty=10000

\bibitem{Ahlfors}
L.~V.~Ahlfors,
\emph{Complex Analysis: An Introduction to the Theory of Analytic Functions of One Complex Variable},
3rd ed., McGraw-Hill, New York, 1979.

\bibitem{AIM}
K.~Astala, T.~Iwaniec and G.~Martin,
\emph{Elliptic Partial Differential Equations and Quasiconformal Mappings in the Plane},
Princeton Mathematical Series~48, Princeton University Press, Princeton, NJ, 2009.
\url{https://doi.org/10.1515/9781400830114}

\bibitem{ABR}
S.~Axler, P.~Bourdon and W.~Ramey,
\emph{Harmonic Function Theory},
2nd ed., Graduate Texts in Mathematics~137, Springer, New York, 2001.
\url{https://doi.org/10.1007/978-1-4757-8137-3}

\bibitem{Dolzhenko}
E.~P.~Dolzhenko,
The work of {D. E. Men'shov} in the theory of analytic functions and the present state of the theory of monogeneity,
Russian Math. Surveys \textbf{47} (1992), no.~5, 71--102.
\url{https://doi.org/10.1070/RM1992v047n05ABEH000943}

\bibitem{Folland}
G.~B.~Folland,
\emph{Real Analysis: Modern Techniques and Their Applications},
2nd ed., John Wiley \& Sons, New York, 1999.

\bibitem{GrayMorris}
J.~D.~Gray and S.~A.~Morris,
When is a function that satisfies the {Cauchy--Riemann} equations analytic?,
Amer. Math. Monthly \textbf{85} (1978), no.~4, 246--256.
\url{https://doi.org/10.1080/00029890.1978.11994567}

\bibitem{Hormander}
L.~H{\"o}rmander,
\emph{The Analysis of Linear Partial Differential Operators {I}: Distribution Theory and Fourier Analysis},
Classics in Mathematics, Springer, Berlin, 2003.
\url{https://doi.org/10.1007/978-3-642-61497-2}

\bibitem{Kuznetsov}
N.~Kuznetsov,
Mean value properties of harmonic functions and related topics (a survey),
J. Math. Sci. (N.Y.) \textbf{242} (2019), no.~2, 177--199.
\url{https://doi.org/10.1007/s10958-019-04473-w}

\bibitem{Looman}
H.~Looman,
\emph{{\"U}ber die Cauchy--Riemannschen Differentialgleichungen},
Nachr. Ges. Wiss. G\"ottingen (1923), 97--108.

\bibitem{Menchoff}
D.~Menchoff,
Sur les fonctions monog{\`e}nes,
Bull. Soc. Math. France \textbf{59} (1931), 141--182.
\url{https://doi.org/10.24033/bsmf.1178}

\bibitem{Ransford}
T.~Ransford,
\emph{Potential Theory in the Complex Plane},
London Mathematical Society Student Texts~28, Cambridge University Press, Cambridge, 1995.
\url{https://doi.org/10.1017/CBO9780511623776}

\bibitem{Trokhimchuk}
Yu.~Yu.~Trokhimchuk,
\emph{Nepreryvnye otobrazheniya i usloviya monogennosti} [Continuous mappings and conditions for monogeneity],
Gos. Izdat. Fiz.-Mat. Lit., Moscow, 1963 (in Russian).

\bibitem{XiaoGuo}
A.~Xiao and Q.~Guo,
An Infinitesimal Circular {Morera} Theorem,
Comput. Methods Funct. Theory, published online 8 December 2026.
\url{https://doi.org/10.1007/s40315-026-00630-w}

\end{thebibliography}
\end{document}